\documentclass[12pt]{article}

\usepackage[utf8]{inputenc}
\usepackage{amsmath,amssymb,latexsym, amsfonts,amsthm}
\usepackage[dvips]{graphicx}

\theoremstyle{plain}%
\newtheorem{theorem}{Theorem}%
\newtheorem{corollary}{Corollary}
\newtheorem{proposition}[theorem]{Proposition}
\newtheorem{lemma}{Lemma}
\theoremstyle{remark}%
\newtheorem{example}{Example}%
\newtheorem{remark}{Remark}%

\theoremstyle{definition}%
\newtheorem{definition}{Definition}%

\newcommand{\F}{\mathbb{F}}
\newcommand{\C}{\mathcal{C}}
\newcommand{\I}{\mathcal{I}}

\newcommand{\w}[1]{\widehat{#1}}
\newcommand{\p}[1]{{#1}^\perp}
\newcommand{\pdi}[2]{\ensuremath{\left\langle #1 , #2 \right\rangle}}

\usepackage{enumitem}

\usepackage{hyperref}

\begin{document}

\title{On orthogonal complement ideals in involutive inner product algebras and applications to LCD group codes}

\author{ Fernanda D. de Melo-Hern\'andez \thanks{Corresponding author}
\thanks{F. D. de Melo-Hernandez (fdmelo@uem.br), Departamento de Matem\'atica, Universidade Estadual de Maring\'a, Av. Colombo 5790, 87020-900, Maring\'a, PR, Brazil.} \and
C\'esar A. Hern\'andez-Melo \thanks{C\'esar A. Hern\'andez-Melo (cahmelo@uem.br), Departamento de Matem\'atica, Universidade Estadual de Maring\'a, Av. Colombo 5790, 87020-900, Maring\'a, PR, Brazil.} 
\and Julio Atilio Dias de Mattos \thanks{Julio Atilio Dias de Mattos (julio98atilio@gmail.com), Departamento de Matem\'atica, Universidade Estadual de Maring\'a, Av. Colombo 5790, 87020-900, Maring\'a, PR, Brazil.}}

\date{}

\maketitle

\abstract{
In this work, we show that given a commutative ring $R$ with identity and an involutive inner product $R$-algebra $A$, $A=Ae\oplus[Ae]^{\perp}$, if and only if, $e$ is a self-adjoint idempotent element in $A$. This result simplifies for commutative inner product $R$-algebras, where the self-adjoint condition is not required. We further characterize LCD codes in finite group algebras $RG$, specifically when $R$ is a chain ring and $G$ is a cyclic group of a particular order.
}

\noindent\textbf{Palavras-chave:} Involutive inner product algebras, Idempotent elements, Orthogonal complement, Group codes, LCD group codes, Cyclic codes, Chain rings.



\maketitle

\section{Introduction}\label{sec1}

In coding theory, given a finite commutative ring $R$ and a positive integer $n$, a linear code $C$ of length $n$ is defined as an $R$-submodule of $R^n$. Equipped with the canonical inner product $\langle x, y \rangle = \sum_{i=1}^n x_i y_i$ on $R^n$, $C$ is called a \emph{linear complementary dual code} (or \emph{LCD code}, for short) if it satisfies the direct sum decomposition $R^n = C \oplus C^\perp$, where $C^\perp = \{y \in R^n \mid \langle x, y \rangle = 0 \text{ for all } x \in C\}$. LCD codes were introduced by Massey \cite{massey1992linear}, who originally considered codes over finite fields $\mathbb{F}_q$. In that foundational work, Massey proved the existence of asymptotically good LCD codes, demonstrating that they meet fundamental bounds relating code dimension and minimum distance. In recent years, interest in LCD codes has surged due to novel cryptographic applications; in particular, binary LCD codes serve as effective countermeasures against hardware security threats such as side-channel and fault-injection attacks (see, e.g., \cite{carlet2016complementary}).

Extending this setting beyond finite fields, Bhowmick et al. \cite{bhowmick2020non} recently established fundamental structural properties for LCD codes over Frobenius rings. In particular, they proved that every LCD code over a finite commutative local Frobenius ring is necessarily free. Consequently, a free code $C$ with generator matrix $M$ is an LCD code if and only if $M M^T$ is non-singular. Frobenius rings serve as a natural framework for ring-based coding theory because they unify prominent algebraic structures, including finite fields, Galois rings (e.g., $\mathbb{Z}_{p^k}$), and finite chain rings.

It has also proven promising to study linear codes as ideals of an $R$-algebra, where $R$ is a finite commutative ring. This approach was introduced in the independent works of Berman \cite{berman} and MacWilliams \cite{macwilliams}, motivated by the research of Peterson \cite{peterson}, who was responsible for algebraically interpreting a special class of codes as ideals in quotient polynomial rings. In this direction, Berman and MacWilliams introduced the concept of group codes, which are ideals of a group algebra $RG$, where $G$ is a finite group. In this context, an ideal $C \subseteq RG$ is called a \emph{linear complementary dual group code} (or simply an \emph{LCD group code}) if $RG = C \oplus C^\perp$.

Motivated by this perspective, in this paper we study LCD codes in the setting of involutive inner-product algebras. Let $A$ be an involutive inner-product $R$-algebra (Definition \ref{iipa}) equipped with inner product $\langle \cdot, \cdot \rangle$. For an ideal $I$ of $A$, its orthogonal dual is defined in the standard way as
\[
I^\perp = \{a \in A \mid \langle a, x \rangle = 0 \text{ for all } x \in I\}.
\]
Our primary objective is to characterize the ideals $I$ for which $A$ admits the direct sum decomposition $A = I \oplus I^\perp$. In other words, we determine precise conditions under which an ideal $I \subseteq A$ is an LCD code, that is, when $I^\perp$ serves as a genuine orthogonal complement to $I$ (see Theorem \ref{main}).

In the setting of group algebras over a field finite, $\mathbb{F}G$, de la Cruz and Willems \cite{de2018group} leveraged representation theory to establish precise conditions for a group code to be an LCD group code in terms of its generating idempotent. Building on their work, our second objective is to generalize these results to LCD group codes over $RG$, where $R$ is any commutative ring with identity and $G$ is a finite group (see Theorem \ref{LCD4}).

Finally, combining our structural results from Section \ref{sec2} with tools from Hernández et al \cite{de2020idempotents}, Ferraz and Polcino \cite{ferraz2007idempotents}, and Silva \cite{silva2012codigos}, we completely characterize all LCD group codes over $RG$ in the case where $R$ is a finite chain ring and $G$ is a cyclic group (see Theorem \ref{A3}).

\section{Splitting of involutive inner product algebras} \label{sec2}

Let $R$ be a ring with identity and $A$ be an $R$-algebra with identity. Recall that an idempotent element $e \in A$ is an element that satisfies $e^2 = e$. 

We will begin by presenting Lemma \ref{LCD1}, a well-known fundamental result that establishes how the direct sum decomposition of an $R$-algebra into left ideals is precisely characterized by the presence of an idempotent element. 
Since this lemma forms the basis for all subsequent algebraic constructions and proofs throughout our manuscript, its proof is provided here for completeness.

\begin{lemma}\label{LCD1}
    Let $A$ be a $R$-algebra as before. Then:
 \begin{enumerate}
        \item If $A=A_1\oplus A_2$, with $A_1$ and $A_2$ being the left ideals of $A$, then there exists an idempotent $e\in A$ such that $A_1=Ae$ and $A_2=A(1-e)$.
        \item If $e\in A$ is an idempotent, then $A=Ae\oplus A(1-e)$.
    \end{enumerate}
\end{lemma}
\begin{proof}
 \begin{enumerate}
        \item Suppose that $A=A_1\oplus A_2$. Then there exist $a_1\in A_1$ and $a_2\in A_2$ such that $1=a_1+a_2$. Thus, $a_1=a_1^2+a_1a_2$ and $a_2=a_2a_1 + a_2^2$. Therefore, $a_1-a_1^2=a_1a_2$ and $a_2-a_2^2=a_2a_1$. Since $A_1$ and $A_2$ are left ideals and $A_1\cap A_2 = 0$, it follows that $a_1a_2=a_2a_1=0$ and $a_1=a_1^2$, $a_2=a_2^2$. Wherefore, $a_1$ and $a_2$ are idempotents elements of $A$.

        Since $a_1\in A_1$ and $a_2\in A_2$, then $Aa_1\subset A_1 $ and $Aa_2\subset A_2$. Now, if $x\in A_1$, then $x=xa_1+xa_2$, thus $x-xa_1=xa_2\in A_1\cap A_2 = 0$, hence $x=xa_1\in Aa_1$. So $A_1=Aa_1$. Similarly,  $A_2=Aa_2$.


        Taking $e=a_1$, we have $1-e = a_2$, and thus it follows that
        $$A=Ae\oplus A(1-e).$$

        \item Let $e\in A$ be an idempotent element. Consider the left ideals $Ae$ and $A(1-e)$ of $A$. Note that $1=e + (1-e)$, so $A = Ae + A(1-e)$. It remains to show that $Ae\cap A(1-e)=0$. Indeed, let $x\in Ae\cap A(1-e)$, then there exist $a,b\in A$ such that $ae=x=b(1-e)$. Since $e^2=e$, it follows that
        $$x=ae=(ae)e=b(1-e)e=b(e-e^2)=0.$$
        Therefore, $A = Ae \oplus A(1-e)$.
    \end{enumerate}
\end{proof}

Next, we will define and establish certain hypotheses that will guide us to the main result of this section.

\begin{definition}\label{involutivealgebra}
Let $A$ be an $R$-algebra. An involution on $A$ is a map $^*: A \rightarrow A$, satisfying the following properties:
\begin{enumerate}[label=(\roman*)]
    \item $(a+b)^* = a^*+b^*,~\forall a,b\in A$;
    \item $(ab)^* = b^*a^*, ~\forall a,b\in A$;
    \item $(r\cdot a)^* = r\cdot a^*, ~\forall r\in R , ~\forall a\in A $; and
    \item $(a^*)^* = a, ~\forall a\in A$.
\end{enumerate}

\end{definition}


\begin{definition}
    Given $a \in A$, we say that $a^*$ is the \textbf{adjoint} of $a$. We say that $a$ is \textbf{self-adjoint} when $a = a^*$.
\end{definition}

\begin{definition}\label{dinnerproduct}
Considering $R$ a commutative ring with identity and $A$ an $R$-algebra. An inner product on $A$ is defined as a symmetric bilinear form $\langle \cdot, \cdot \rangle: A \times A \rightarrow R$, wich is also non-degenerate, that is
$
\text{if } \langle x, a \rangle = 0,\hspace{0.2cm} \text{for all }\hspace{0.2cm} a \in A,\hspace{0.2cm} \text{then}\hspace{0.2cm} x = 0.
$

\end{definition}

The dual of a left ideal $\mathcal{I}$ of $A$ is defined in the usual way, that is,
$$
\p{\mathcal{I}} = \left\{ a\in A; ~\pdi{a}{b}=0, \forall b\in \mathcal{I} \right\}.
$$

Now, assume that the involution $^*$ is compatible with the inner product, meaning that for all $a, b, c \in A$, the following equalities hold: 

\begin{equation}\label{compa}
\pdi{ab}{c} = \pdi{a}{cb^*} = \pdi{b}{a^*c}.
\end{equation}
This allows us to show that, for a left ideal $\mathcal{I}$ of $A$ the dual of $\mathcal{I}$ is also a left ideal of $A$. Indeed, from the definition of ineer product given above, it is easilly  verified that $0\in \p{\mathcal{I}}$ and that for all $x,y\in \p{\mathcal{I}}$, $x-y\in\p{\mathcal{I}}$. Now, consider $x\in \p{\mathcal{I}}$ and $a\in A$, from the compatibility relation in (\ref{compa}), for $b\in \mathcal{I}$, it follows that
$$
\pdi{ax}{b} = \pdi{x}{a^*b} = 0.
$$
This shows that $\p{\mathcal{I}}$ is a left ideal of $A$.

\begin{definition}\label{iipa}
    An $R$-algebra $A$ endowed with an involution $^*: A\rightarrow A$ and an inner product $\langle\cdot, \cdot\rangle: A\times A\to R$ satisfying the compatibility relation given in (\ref{compa}) is called an \textbf{involutive inner product algebra}, denoted by $(A, ^*, \langle\cdot, \cdot\rangle)$. 
\end{definition}

Next, we discuss some examples illustrating Definition \ref{iipa}.


\begin{example}\label{ex1}
   Let $R$ be a commutative ring with identity, $M_n(R)$ be the algebra of square matrices of order $n$ with coefficients in $R$. It is well known that the transpose of a matrix $S \rightarrow S^{t}$ is an involution in $M_n(R)$ over the ring $R$. In addition, considering the symmetric, non-degenerated bilinear form $\pdi{\cdot}{\cdot}:M_n(R) \times M_n(R) \rightarrow R$ defined by $\pdi{S}{T}= tr(T^tS)$ where $tr$ denotes the trace map. It is verified that
   $$
   \pdi{ST}{U}=\pdi{T}{S^tU}=\pdi{S}{UT^t},
   $$
   for any matrices $S,T,U \in M_n(R)$. Thus, $(M_n(R), ^t, \langle\cdot, \cdot\rangle)$ is an involutive inner product algebra.


\end{example}

\begin{example}\label{ex2}
Let $R$ be a commutative ring with identity, $G$ a finite group and $RG$ the group algebra with coefficients in $R$. It is well known that the map 
\begin{equation}\label{classicalinvo}
\sum_{g\in G}a_g g \rightarrow \left(\sum_{g\in G}a_g g\right)^* = \sum_{g\in G}a_g g^{-1}
\end{equation}
defines the classical involution on $RG$. And the function $\pdi{\cdot }{ \cdot }: RG\times RG \rightarrow R $ given by 
\begin{equation}\label{definner}
\pdi{\sum_{g\in G}a_g g}{\sum_{h\in G}b_h h} = \sum\limits_{g\in G}a_gb_g
\end{equation}
defines the classical inner product on $RG$. Additionally, this inner product is $G$-invariant on $RG$, that is, $\pdi{ag\ }{bg\ } = \pdi{a\ }{b\ }$ for all $a, b \in RG$ and $g \in G$. This property allow us to prove the combatibility relation given in (\ref{compa}). Therefore, $(RG, ^*, \langle\cdot, \cdot\rangle)$ is an involutive inner product algebra.
\end{example}

\begin{example}\label{ex3}
Assuming $R$ a commutative ring with identity, $A$ a commutative $R$-algebra endowed with an inner product $\langle\cdot , \cdot\rangle: A\times A\rightarrow R$ satisfying the following compatibility relation
\begin{equation}\label{compa2}
\langle ab,c\rangle=\langle a, cb \rangle=\langle b, ac \rangle,
\end{equation}
for all $a,b,c\in R$ and considering the identity involution on $A$ given by  $x \rightarrow x^{*_i}=x$. Then  $(A,^{*_i}, \langle \cdot,\cdot \rangle)$ is acommutative involutive inner product algebra. 
\end{example}

Inspired on the example (\ref{ex3}), we introduce the following definition.

\begin{definition}
A commutative $R$-algebra $A$ endowed with an inner product $\langle\cdot, \cdot\rangle: A\times A\to R$ satisfying the compatibility relation given in (\ref{compa2}) is called an \textbf{inner product algebra}. 
\end{definition}

Considering $R$ a commutative ring with identity and $A$ a commutative $R$-algebra, the example (\ref{ex3}) shows that all inner product algebra is trivially an involutive inner product algebra. In the following result, it will be proven that all commutative involutive inner product algebra is an inner product algebra. 

\begin{lemma}\label{inner_i}
Let $(A,^*,\langle\cdot,\cdot\rangle)$ be a coomutative involutive inner product algebra. The function 
\begin{equation*}\label{inneri}
\langle\cdot, \cdot\rangle_i: A\times A\to R, \hspace{0.5cm} 
\langle x,y \rangle_i= \langle x,y^*\rangle, 
\end{equation*}
defines an inner product on $A$ satisfying the compatibility relation given in (\ref{compa2}).
Hence, $(A, \langle\cdot,\cdot \rangle_i)$ is an inner product algebra.
\end{lemma}
\begin{proof}
The proof follows directly from the properties of the involution and the inner product defined on the algebra. The reader can easily verify the details.
\end{proof}

We are now in a position to establish the main results of this section.

\begin{theorem}\label{main}
    Let $(A,^*,\langle\cdot,\cdot\rangle)$ be an involutive inner product $R$-algebra and $\I$ be a left ideal of $A$. $A = \I \oplus \p{\I}$, if and only if, there exists a self-adjoint idempotent element $e \in A$ such that $\I = Ae$.
\end{theorem}
\begin{proof}
    Firstly, suppose that $\I$ is such that $A = \I \oplus \p{\I}$. Since $\I$ and $\p{\I}$ are left ideals of $A$, by Lemma \ref{LCD1}, there exists an idempotent $e \in A$ such that $\I = Ae$ and $\p{\I} = A(1-e)$. Now we need to show that $e$ is self-adjoint. For this, take any $a \in A$, we have that $ae \in \I$, thus
    $$0 = \pdi{ae}{1-e} = \pdi{a}{(1-e)e^*}.$$
    Since $a \in A$ is arbitrary, it follows that $\pdi{x}{(1-e)e^*} = 0$ for all $x \in A$. As the bilinear form $\pdi{\cdot }{ \cdot }$ is non-degenerate, we have $(1-e)e^* = 0$, i.e., $e^* = ee^* $. Using the properties of the involution, it follows that
    $$e = (e^*)^* = (ee^* )^* =  (e^*)^* e^* = e e^*  = e^*.$$
    Therefore, $e$ is a self-adjoint idempotent.

    Conversely, suppose that $\I = Ae$, where $e \in A$ is such that $e^2 = e = e^*$. By Lemma \ref{LCD1}, since $e$ is an idempotent, we have $A = Ae \oplus A(1-e)$. We will show that $\p{\I} = A(1-e)$. Indeed, given $a \in A$, we have $ae \in Ae = \I$, and
    $$\pdi{ae}{1-e} = \pdi{a}{(1-e)e^*} = \pdi{a}{e-e} = 0.$$
    Thus, $A(1-e) \subset \p{\I}$. On the other hand, given $x \in \p{\I}$ them $\pdi{ae}{x} = 0$ for all $a \in A$. Thus,
    $$0 = \pdi{ae}{x} = \pdi{a}{xe^*} = \pdi{a}{xe}, \quad \forall ~a \in A.$$
    Again, since $\pdi{\cdot }{ \cdot }$ is non-degenerate, it follows that $xe = 0$. As $x \in A = Ae \oplus A(1-e)$, there exist $x_1, x_2 \in A$ such that $x = x_1e + x_2(1-e)$. Therefore,
$$
       0= xe =  x_1 e^2 +  x_2 (e-e^2) = x_1 e +  x_2(e - e) = x_1e.
$$
    Thus, $x = x_2(1-e) \in A(1-e)$. Concluding that $\p{\I} \subset A(1-e)$. Therefore $\p{\I} = A(1-e)$ and $A = \I \oplus \p{\I}$. 
\end{proof}

\begin{remark}
    Proof of Theorem \ref{main} implies that when $e$ is a self-adjoint idempotent, then the dual of $\mathcal{I}=Ae$ is exactly $\p{\mathcal{I}}=A(1-e)$.
\end{remark}

\begin{corollary}\label{main2}
    Let $(A,\langle\cdot,\cdot\rangle)$ be acommutative inner product $R$-algebra and $\I$ be a left ideal of $A$. $A = \I \oplus \p{\I}$, if and only if, there exists an idempotent element $e \in A$ such that $\I = Ae$.
\end{corollary}

\begin{proof} From example \ref{ex3}, it follows that $(A,^{*_i},\langle\cdot,\cdot\rangle)$ is acommutative involutive inner product algebra.
Since every idempotent element $e\in A$ is self-adjoint, then Theorem \ref{main} immediately implies that $A=\I \oplus \p{\I}$, where $\I=Ae$ and $\I^{\perp}=A(1-e)$. The other implication is easily verified. 
\end{proof}

\begin{example}\label{ex4}
Let $R=\mathbb{Z}_7$ be the ring of integers modulo 7, $G=C_3$ be the cyclic group of order 3 and $RG$ the group algebra defined in Example \ref{ex2}. The non-trivial idempotents of $\mathbb{Z}_7C_3$ are given by:
\begin{equation*}\label{IdempZ_7C_3}
\begin{aligned}
e_1&=3+g+4g^2,\hspace{1.5cm}e_2=3+2g+2g^2,\hspace{1.5cm} e_3=3+4g+g^2,\\
1-e_1&=5+6g+3g^2,\hspace{0.77cm} 1-e_2=5+5g+5g^2,\hspace{0.94cm} 1-e_3=5+3g+6g^2.
\end{aligned}
\end{equation*}
Considering $\mathbb{Z}_7C_3$ as the involutive inner product algebra $(\mathbb{Z}_7C_3,^*,\langle\cdot,\cdot\rangle)$ with the involution $^*$ and inner product $\langle\cdot,\cdot\rangle$ defined in Example \ref{ex2}, it is easily verified that the only self-adjoint idempotent elements of $\mathbb{Z}_7C_3$ are $e_2$ and $1-e_2$. Consequently, Theorem \ref{main} implies the splitting 
\begin{equation*}\label{splittingZ_7C_3}
\mathbb{Z}_7C_3=\mathbb{Z}_7C_3e_2\oplus \mathbb{Z}_7C_3(1-e_2),
\end{equation*}
with the additional property that the orthogonal ideal $[\mathbb{Z}_7C_3e_2]^{\perp}$ with respect to the inner product $\langle\cdot,\cdot\rangle$  is equal to $\mathbb{Z}_7C_3(1-e_2)$.

Similarly, considering $\mathbb{Z}_7C_3$ as the inner product algebra $(\mathbb{Z}_7C_3,\langle\cdot,\cdot\rangle_i)$ defined in Lemma \ref{inner_i}. Corollary \ref{main2} implies that the idempotent elements 
$e_1$, $e_2$, and $e_3$ also induce the following splittings of the group algebra:
\begin{equation}\label{ThreSplitting}
\begin{aligned}
\mathbb{Z}_7C_3&=\mathbb{Z}_7C_3e_1\oplus \mathbb{Z}_7C_3(1-e_1),\\
\mathbb{Z}_7C_3&=\mathbb{Z}_7C_3e_2\oplus \mathbb{Z}_7C_3(1-e_2),\\
\mathbb{Z}_7C_3&=\mathbb{Z}_7C_3e_3\oplus \mathbb{Z}_7C_3(1-e_3)
\end{aligned}
\end{equation}
with the additional property that the orthogonal complements $[\mathbb{Z}_7C_3e_1]^{\perp}=\mathbb{Z}_7C_3(1-e_1)$, $[\mathbb{Z}_7C_3e_2]^{\perp}=\mathbb{Z}_7C_3(1-e_2)$, and $[\mathbb{Z}_7C_3e_3]^{\perp}=\mathbb{Z}_7C_3(1-e_3)$, where the orthogonal complement is computed with respect to the inner product
$\langle\cdot, \cdot\rangle_i$.
\end{example}
\begin{corollary}\label{cor2}
Let $R$ be a commutative ring with identity, $G$ be a commutative finite group and $H$ a subgroup of $G$. If
$$
x=x_ee+\sum_{g\in H\setminus \{e\}} x_gg
$$
is an idempotent element in the group algebra $RG$. Then the identity
\begin{equation}\label{iden}
(1-x_e)x_e=\sum_{g\in H\setminus \{e\}} x_gx_{g^{-1}}
\end{equation}
holds in the ring $R$.
\end{corollary}
\begin{proof} Since the ring $R$ and the group $G$ are commutative, the group algebra $RG$ is commutative. Example \ref{ex2} and Lemma \ref{inner_i} imply that $(RG,\langle\cdot,\cdot\rangle_i)$ is an inner product algebra. Since $x$ is an idempotent element in $RG$, Corollary \ref{main2} implies that $[RGx]^{\perp}=RG(1-x)$, where the orthogonal complement is computed with respect to the inner product 
$\langle\cdot, \cdot\rangle_i$. As a consequence of that fact, it holds that
$\langle 1-x,x\rangle_i=\langle 1-x,x^*\rangle=0$.
Since
$$
1-x=(1-x_e)e+\sum_{g\in H\setminus \{e\}} (-x_g)g
$$
and
$$
x^{*}=x_ee+\sum_{g\in H\setminus \{e\}} x_gg^{-1}=x_ee+\sum_{g\in H\setminus \{e\}} x_{g^{-1}}g.
$$
Finally, from (\ref{definner}), it is obtained 
$$
(1-x_e)x_e-\sum_{g\in H\setminus \{e\}} x_gx_{g^{-1}}=0,
$$
where (\ref{iden}) follows easily.
\end{proof}
\begin{remark}
Under the conditions of the previous corollary, it follows that if $x$ is an idempotent element in the group ring $RG$, then  
$$
\langle x,x\rangle_i=x_e, 
$$
that is, $\langle x,x\rangle_i$ is the trace of the element $x\in RG$. 
\end{remark}
\begin{corollary}
Let $R$ be a commutative ring with identity, $G$ be a commutative finite group and $H$ a subgroup of $G$. Assuming that
$$
x=x_ee+\sum_{g\in H\setminus \{e\}} x_gg
$$
is an idempotent element in the group algebra $RG$. Then the following properties are satisfied:
\begin{enumerate}
\item If $x_g=\alpha\in R$ for all $g\in H$ and $\alpha$ is a unit in $R$, then $|H|$ must be a unit in $R$ and $\alpha=|H|^{-1}$. 
\item If $x_e$ is an idempotent element in $R$, then the following identity holds in $R$
$$
\sum_{g\in H\setminus \{e\}} x_gx_{g^{-1}}=0.
$$
\item If $x^{*}=x$ and for all $g\in H$, $x_g$ is an idempotent element in the ring $R$, then
$$
\sum_{g\in H\setminus \{e\}} x_g=0.
$$
\end{enumerate}
\end{corollary}
\begin{proof} The proof of this result follows immediatelly from the identity in (\ref{iden}), corollary \ref{cor2}.
\end{proof}

\section{Group codes with complementary dual}

A code group $\mathcal{C}$ over a finite commutative ring $R$ with unity is an ideal over the group algebra $RG$, where $G$ is a finite group.

In this section, by means of Theorem \ref{main} we characterize the group codes with complementary dual (which is abbreviated to LCD code), i.e., those that behave as a legitimate orthogonal complement. In order to do that we will consider the involutive inner product algebra $(RG,^*,\langle\cdot, \cdot\rangle)$ with $^*$ the classical involution and $\langle\cdot, \cdot\rangle$ the classical inner product, as defined in Example \ref{ex2}.





Formally, an LCD code over a ring is defined as follows.

\begin{definition}
    Let $\C$ be a group code of $RG$. The group code $\C$ is called a group code with complementary dual or LCD group code when 
    $$RG=\C \oplus \p{\C}.$$
\end{definition}
 
In \cite{de2018group}, de la Cruz and Willems demonstrated the following result for the case where $R$ is a finite field. With the Theorem \ref{main} we were able to demonstrate this result for the more general case where $R$ is a commutavive ring with identity, as follows:

\begin{theorem}\label{LCD4}
    Let $\C$ be a group code of $RG$. The code $\C$ is an LCD code of $RG$ such that $RG = \C \oplus \p{\C}$ if and only if there exists a self-adjoint idempotent $e \in RG$ such that $\C = RGe$.
\end{theorem}
\begin{proof}
    Follows directly from Theorem \ref{main}.
\end{proof}

In next subsection, we will characterize all the LCD codes in $RG$, with $R$ a finite commutative chain ring and $G$ a finte cyclic group.

\subsection{Group codes over finite commutative chain ring}

 Let $R$ be a finite commutative chain ring with identity and $G$ a commutative group. It is well known that $R$ contains a unique maximal nilpotent ideal $N=\langle a\rangle$ for some $a\in R$. If $t$ denotes the nilpotency index of $a$, and $q$ the characteristic of the residue field $\F=R/\langle a\rangle$, it follows of technique of lifting idempotents elements \cite{de2020idempotents} that the set, $E(RG)$, of idempotent elements in the $RG$ is given by  
\begin{equation}\label{few}
E(RG)=\left\{e^{r}: r=q^{t-1}~\text{and}~ \bar{e}\in E(\F G)\right\}.
\end{equation}

Considering $G$ as a cyclic group of order $p^n$ where $\text{gcd}(p,q)=1$, it is know that the group algebra $\mathbb{F}G$ is semisimples. Consequently, there exists a family of pairwise orthogonal primitive idempotents, $\{\bar{e_0}, \bar{e_1}, \cdots, \bar{e_n}\}$ whose sum is equal to 1, such that 
$$\F G = \F G \bar{e_0} \oplus \F G \bar{e_1} \oplus \cdots \oplus \F G \bar{e_n}.$$




Let $G_i$ be a subgroup of order $p^{n-i}$ of $G$ and 
$$\widehat{G_i} = \displaystyle{\frac{1}{|G_i|} \sum_{g\in G_i} g}.$$
It is easy to see that $\widehat{G_i}$ is an idempotent of $\mathbb{F}G$. 

For each subgroup $G_i$ of $G$ define $\bar{e_i} = \widehat{G_i} - \widehat{G_{i-1}}$, where $i= 1,2,...,n$. In \cite{ferraz2007idempotents}, Ferraz and Polcino Milies obtain the following:

\begin{lemma}\cite[Lemma 3]{ferraz2007idempotents} \label{idempotentes}
The elements $\bar{e_i}$, defined as earlier together with $\bar{e}_0 = \widehat{G}$ form a set of pairwise orthogonal idempotents of $\mathbb{F}G$ whose sum is equal to 1.
\end{lemma}

\begin{corollary}\cite[Corollary 4]{ferraz2007idempotents}
        Let $\mathbb{F}$ be a finite field of order $q^m$, and let $G$ be a cyclic group of order $p^n$.
Then, the set of idempotents $\{\bar{e_0},\bar{e_1},\dots, \bar{e_n}\}$ as previously defined is the set of primitive idempotents of $\mathbb{F}G$ if and only if one of the following holds:
\begin{enumerate}
    \item $p = 2$, and either $n = 1$ and $q$ is odd or $n = 2$ and $q^m \equiv 3 \pmod 4$.
    \item $p$ is an odd prime and $o(q^m) = \Phi(p^n)$ in $U(\mathbb{Z}_{p^n})$.
\end{enumerate}
\end{corollary}





Next, we will the characterize LCD codes in $\mathbb{F}G$. As the group algebra $\mathbb{F}G$ is semisimple, every ideal takes the form 
$\mathcal{C} = \displaystyle{\oplus_{j\in J} \mathbb{F}G \bar{e_j}}$ where $J \subset \{0, 1, . . . , n\}$. 


\begin{proposition}\label{chain1}
Let $\bar{e_0}, \bar{e_1}, ..., \bar{e_n}$ be the idempotent elements in $\F G$ defined in Lemma \ref{idempotentes}. Then, the codes $\C = \displaystyle{\oplus_{j \in J} }\F G \bar{e_j}$ where $J \subset \{0, 1, \dots, n\}$, are LCD codes in $\F G$.
\end{proposition}
\begin{proof}
Note that, since $G$ is finite group, for $i=0,1,\dots , n$ we have
$${\w{G}_i}^*=\displaystyle{\frac{1}{|G_i|}} \sum\limits_{g\in G_i}g^{-1}=\displaystyle{\frac{1}{|G_i|}} \sum\limits_{g\in G_i}g = {\w{G}_i},$$
thus $\w{G}_i$ is self-adjoint in $\F G$, for all $i=0,1\dots , n$. And, 
$$\bar{e_i}^* = (\widehat{G_i} - \widehat{G_{i-1}})^* = \widehat{G_i}^* - \widehat{G_{i-1}}^* = \widehat{G_i} - \widehat{G_{i-1}} = \bar{e_i}$$
thus $e_0$ and $e_i$, $i=1,2,\dots , n$, are also self-adjoint in $\mathbb{F}G$. Therefore by Theorem \ref{LCD4}, the ideals generated by $\bar{e_0}$ and $\bar{e_i}$, $i=1,2,\dots , n$ are LCD codes in $\mathbb{F} G$ .

Now, consider the ideal $\mathcal{C} = \displaystyle{\oplus_{j \in J }}\mathbb{F} G \bar{e_j}$. Because $\bar{e_i}\bar{e_j}=0$ whenever $i\neq j$, we can see that  $\bar{e_i}\sum\limits_{j\in J} \bar{e_j}= \bar{e_i}$ for every $i\in J$. Thus, by taking $\bar{E}=\sum\limits_{j\in J}\bar{e_j}$, we can conclude that $\mathbb{F}G\bar{e_i}\subset \mathbb{F}G\bar{E}$, for all $i\in J$. And since $\bar{E}\in \mathcal{C}$, it follows that  $\mathcal{C}=\mathbb{F}G\bar{E}$.

Moreover,
$$\bar{E}^*=\left(\sum\limits_{j\in \mathcal{C}}\bar{e_j}\right)^*=\sum\limits_{j\in \mathcal{C}}\bar{e_j}^*=\sum\limits_{j\in \mathcal{C}}\bar{e_j}=\bar{E}.$$
Thereby, from Theorem \ref{LCD4}, $\mathcal{C}$ is also an LCD code of $\mathbb{F} G$.
\end{proof}

With the lifting of idempotent elements, we have
$$RG = RG e_0^r \oplus RG e_1^r \oplus \cdots \oplus RG e_n^r$$
with $r= q^{t-1}$ and since $\widehat{G_i}$ is a idempotent in $RG$, follow that
$$RG = RG e_0 \oplus RG e_1 \oplus \cdots \oplus RG e_n$$
with $e_0=\widehat{G_0}$ and $e_i = \widehat{G_i} - \widehat{G_{i-1}}$ lifted idempotents of $\bar{e_i}$, $0\leq i\leq n$, which compose a set of  orthogonal primitive idempotents of $RG$. 

Our next goal is to determine all the LCD codes of $RG$. To this end, we will first  characterize the ideals of $RG$ using the idempotents $e_i$, ${0\leq i \leq n}$, and powers of the generator of the maximal ideal $N=\langle a \rangle$ of $R$, a result that has been previously established in the doctoral thesis \cite{silva2012codigos}

\begin{proposition}\label{A1}
  If $\mathcal{C}$ is an ideal of $RGe_i$, for some $i=0,1,\dots ,m$, then $\mathcal{C}=\langle a^{k_i}e_i\rangle$, with $0\leq k_i \leq t$.
\end{proposition}
\begin{proof}
  Clearly we have that $RGe_i = \langle a^0 e_i\rangle$ and $0=\langle a^te_i\rangle $, since $a^t=0$. Let $\mathcal{C}$ be a proper ideal of $RGe_i$ and let $x\in \mathcal{C}$ be non-zero. Note that $\frac{RGe_i}{NGe_i} \simeq \mathbb{F} Ge_i$ which is a simple commutative component with unity of $\mathbb{F} G$. Then, $\mathbb{F} Ge_i$ is a field, therefore, $NGe_i$ is a maximal ideal of $RGe_i$. Since $e_i$ is a primite idempotent by \cite[Theorem VII.8]{mcdonald1974finite} it is known that $RGe_i$ is a local ring, so $NGe_i$ is the unique maximal ideal. Then we have $\mathcal{C} \subset NGe_i$ and thus $x \in NGe_i$. Recalling that $N=\langle a \rangle $, we can write
  \begin{equation*}
    x=\sum_{g\in G} (r_ga)ge_i = \left(\sum_{g\in G} r_gg\right)ae_i,
  \end{equation*}
  with $r_g\in R$, for all $g\in G$. Then $x\in \langle ae_i \rangle$. Therefore $\mathcal{C}\subset \langle ae_i \rangle$.

  Now, let $k$ be the largest positive integer such that $\mathcal{C} \subset \langle a^ke_i \rangle$, clearly $0<k<t$. Then, there exists $y\in \mathcal{C}$ such that $y\not\in \langle a^{k+1}e_i \rangle$. We will prove that $y=ra^ke_i$, with $r\in RGe_i$ invertible. Indeed, suppose that $r$ is not invertible, then $r\in NGe_i$. Then, there exists $w\in RGe_i$ such that $r=wae_i$ and thus
  \begin{equation*}
    y=r a^ke_i=w a^{k+1}e_i \in \langle a^{k+1}e_i\rangle,
  \end{equation*}
  which is a contradiction. Thus $r$ is invertible in $RGe_i$, with this, we have
  \begin{equation*}
    a^ke_i = a^k (r r^{-1})e_i = (r a^ke_i)r^{-1} \in \mathcal{C},
  \end{equation*}
  since $y= ra^ke_i \in \mathcal{C}$. Therefore $\langle a^ke_i\rangle \subset \mathcal{C}$, concluding that $\mathcal{C} = \langle a^ke_i\rangle $.
\end{proof}

\begin{theorem}\label{A3}
 If $\mathcal{C}$ is an ideal of $RG$, then
  $$\mathcal{C} = \langle a^{k_0}e_0 \rangle \oplus \langle a^{k_1}e_1 \rangle \oplus \cdots \oplus \langle a^{k_m}e_m \rangle ,$$
  with $0\leq k_i \leq t$, for all $i=0,1,\dots ,m$.
\end{theorem}
\begin{proof}
  Let $\mathcal{C}$ be a proper ideal of $RG$. Since $RG$ is a finite ring, it follows that $\mathcal{C}$ has finitely many elements. In this way, we can list the elements of $\mathcal{C} = \{x_1,x_2, \dots , x_s \}$. Since $e_0,e_1,\dots ,e_m$ are orthogonal primitive idempotents, we can write $1=e_0+e_1+\cdots +e_m$. Thus,
  \begin{align*}
    x_1 &= x_1e_0+x_1e_1+\cdots + x_1e_m & \\
    x_2 &= x_2e_0+x_2e_1+\cdots + x_2e_m & \\
    &\vdots & \\
    x_s &= x_se_0+x_se_1+\cdots + x_se_m .&
  \end{align*}
  Note that each $x_je_i \in RGe_i$, for all $i\in \{0,1,\dots ,m\}$ and all $j\in \{1,2,\dots ,s\}$. Since, for each $i \in \{0,1,\dots , m\}$, we have that $RGe_i$ is a chain ring, then there exists $j_i \in \{1,2,\dots ,s\}$ such that $\langle x_{j} e_i \rangle \subset \langle x_{j_i}e_i \rangle$, for all $j\in \{1,2,\dots , s\}$. From Proposition \ref{A1}, for each $i \in \{0,1,\dots , m\}$, we have $\langle x_{j_i}e_i \rangle = \langle a^{k_i}e_i \rangle$, where $0\leq k_i \leq t$. Thus, given $j\in \{1,2,\dots ,s\}$, we have that
  \begin{align*}
    x_j = x_je_0+x_je_1+\cdots + x_je_m \in & ~ \langle x_{j} e_0 \rangle + \langle x_{j} e_1 \rangle + \cdots + \langle x_{j} e_m \rangle \\
    \subset &  \langle x_{j_0} e_0 \rangle + \langle x_{j_1} e_1 \rangle + \cdots + \langle x_{j_m} e_m \rangle \\
    = &  \langle a^{k_0} e_0 \rangle + \langle a^{k_1} e_1 \rangle + \cdots + \langle a^{k_m} e_m \rangle .
  \end{align*}
  Therefore $\mathcal{C} \subset \langle a^{k_0} e_0 \rangle + \langle a^{k_1} e_1 \rangle + \cdots + \langle a^{k_m} e_m \rangle $. Note that, since $x_{j_i} \in \mathcal{C}$, for all $j_i \in \{1,2,\dots ,s\}$, then $x_{j_i}e_i \in \mathcal{C}$, so $\langle a^{k_i}e_i \rangle = \langle x_{j_i}e_i \rangle \subset \mathcal{C}$, for all $i\in \{0,1,\dots ,m\}$. Concluding that $\mathcal{C} = \langle a^{k_0} e_0 \rangle + \langle a^{k_1} e_1 \rangle + \cdots + \langle a^{k_m} e_m \rangle $. Since $RGe_i \cap RGe_j = 0$, when $i\neq j$, it follows that $\mathcal{C} = \langle a^{k_0} e_0 \rangle \oplus \langle a^{k_1} e_1 \rangle \oplus \cdots \oplus \langle a^{k_m} e_m \rangle $.
\end{proof}

We are now able to characterize the LCD codes among the ideals of $RG$.

\begin{proposition}\label{6}
For $J \subset \{0, 1, \dots, n\}$. The codes $\C = \displaystyle{\oplus_{j \in J} }R G {e_j}$, are LCD codes in $R G$.
\end{proposition}
\begin{proof}
Analogously to what we did in Proposition \ref{chain1}, we have
  $$\mathcal{C} = RGE,$$
  where $E = \sum\limits_{i \in J} e_i$ is an idempotent of $RG$.   In the same way as before we have that $E^* = E$, that is, $E$ is a self-adjoint idempotent in $RG$. Hence $\mathcal{C}$ is an LCD code of $RG$.
\end{proof}

\begin{proposition}\label{7}
 Let $\mathcal{C} = \langle a^{k_0}e_0 \rangle \oplus \langle a^{k_1}e_1 \rangle \oplus \cdots \oplus \langle a^{k_n}e_n \rangle ,$ with $0\leq k_i \leq t$, be an ideal of $RG$. If for some $l\in \{0,1,\dots , n\}$ we have $0<k_{l}<t$, then $\mathcal{C}$ is not an LCD code.
\end{proposition}
\begin{proof}
  Consider the ideal $\langle a^{t - k_{l}}e_{l} \rangle$ of $RG$. Let $x \in \mathcal{C}$, then
  $$x = x_0 a^{k_0}e_0 + x_1a^{k_1}e_1 + \cdots +  x_na^{k_n}e_n ,$$
  where $x_0,x_1,\dots ,x_n \in RG$. Observe that since $e_0,e_1,\dots e_n$ are orthogonal and self-adjoint idempotents, then
  \begin{align*}
    \langle a^{t - k_{l}}e_{l}, x \rangle & = \langle a^{t - k_{l}}e_{l}, x_0 a^{k_0}e_0 + x_1a^{k_1}e_1 + \cdots +  x_na^{k_n}e_n \rangle \\
    & = \langle a^{t - k_{l}}e_{l}, x_0 a^{k_0}e_0 \rangle + \cdots + \langle a^{t - k_{l}}e_{l}, x_l a^{k_l}e_l \rangle + \cdots + \langle a^{t - k_{l}}e_{l}, x_n a^{k_n}e_n \rangle\\
    & = \langle a^{t - k_{l}}, x_0 a^{k_0}e_0e_{l}^* \rangle + \cdots + \langle a^{t - k_{l}}, x_l a^{k_l}e_le_{l}^* \rangle + \cdots + \langle a^{t - k_{l}}, x_n a^{k_n}e_ne_{l}^* \rangle\\
    & = \langle a^{t - k_{l}}, x_0 a^{k_0}e_0e_{l} \rangle + \cdots + \langle a^{t - k_{l}}, x_l a^{k_l}e_le_{l} \rangle + \cdots + \langle a^{t - k_{l}}, x_n a^{k_n}e_ne_{l} \rangle\\
    & =  \langle a^{t - k_{l}}, x_l a^{k_l}e_l \rangle\\
    & =  a^{t - k_{l}}a^{k_l}\langle 1, x_l e_l \rangle\\
    & =  a^{t - k_{l}+k_l}\langle 1, x_l e_l \rangle\\
    & =  a^{t}\langle 1, x_l e_l \rangle\\
    & =  0.
  \end{align*}
  Since $x\in \mathcal{C}$ is arbitrary, it follows that $a^{t - k_{l}}e_{l} \in \mathcal{C}^\perp$. Therefore $\langle a^{t - k_{l}}e_{l} \rangle \subset \mathcal{C}^\perp$.

  Since $0<k_l<t$, then $0\neq a^{k_l}e_l\in \mathcal{C}$. Moreover, $0<t-k_l<t$ and, as we have seen, $0\neq a^{t-k_l}e_l\in \mathcal{C}^\perp$. Consider the following cases:
  \begin{enumerate}[label=(\roman*)]
    \item If $k_l< t-k_l$, then $\langle a^{k_l}e_l \rangle \supset \langle a^{t-k_l}e_l \rangle $, that is, $a^{t-k_l}e_l \in \langle a^{k_l}e_l \rangle \subset\mathcal{C}$. Therefore $\mathcal{C}\cap \mathcal{C}^\perp \neq \{0\}$.
    \item If $k_l\geq t-k_l$, then $\langle a^{k_l}e_l \rangle \subset \langle a^{t-k_l}e_l \rangle $, that is, $a^{k_l}e_l \in \langle a^{t-k_l}e_l \rangle \subset\mathcal{C}^\perp$. Therefore $\mathcal{C}\cap \mathcal{C}^\perp \neq \{0\}$.
  \end{enumerate}
  In both cases, the code $\mathcal{C}$ has a non-trivial intersection with its dual. Therefore $\mathcal{C}$ is not LCD code.
\end{proof}

\bibliographystyle{plain}
\bibliography{ref}

@book{mcdonald1974finite,
  title     = {Finite Rings with Identity},
  author    = {McDonald, Bernard R.},
  year      = {1974},
  publisher = {Marcel Dekker},
  address   = {New York},
  series    = {Pure and Applied Mathematics},
  volume    = {28},
  isbn      = {978-0-8247-6161-5}
}

@article{ferraz2007idempotents,
  title={Idempotents in group algebras and minimal abelian codes},
  author={Ferraz, Raul Antonio and Milies, C{\'e}sar Polcino},
  journal={Finite Fields and Their Applications},
  volume={13},
  number={2},
  pages={382--393},
  year={2007},
  publisher={Elsevier}
}

@article{de2020idempotents,
  title={On idempotents of a class of commutative rings},
  author={Melo Hern{\'a}ndez, Fernanda D and Hern{\'a}ndez Melo, C{\'e}sar A and Tapia-Recillas, Horacio},
  journal={Communications in Algebra},
  volume={48},
  number={9},
  pages={4013--4026},
  year={2020},
  publisher={Taylor \& Francis}
}

@book{silva2012codigos,
  title={C{\'o}digos c{\'\i}clicos sobre an{\'e}is de cadeia},
  author={Silva, Anderson Tiago },
 address		= {S{\~a}o Paulo},  
year={2012},
  publisher={Tese de doutorado, Universidade de S{\~a}o Paulo}
}

@article{de2018group,
  title={On group codes with complementary duals},
  author={de la Cruz, Javier and Willems, Wolfgang},
  journal={Designs, Codes and Cryptography},
  volume={86},
  pages={2065--2073},
  year={2018},
  publisher={Springer}
}

@article{massey1992linear,
  title={Linear codes with complementary duals},
  author={Massey, James L},
  journal={Discrete Mathematics},
  volume={106},
  pages={337--342},
  year={1992},
  publisher={Elsevier}
}

@article{berman,
  title={Semisimple cyclic and Abelian codes. II},
  author={Berman, SD},
  journal={Cybernetics},
  volume={3},
  number={3},
  pages={17--23},
  year={1967},
  publisher={Springer}
}

@article{macwilliams,
  title={Binary codes which are ideals in the group algebra of an Abelian group},
  author={MacWilliams, FJ},
  journal={Bell System Tech.},
  volume={49},
  number={},
  pages={987--1011},
  year={1970},
  publisher={}
}

@article{peterson,
  title={Cyclic Codes for Error Detection},
  author={Peterson, W W and Brown, D T},
  journal={Proceedings of the IRE},
  volume={49},
  number={1},
  pages={228--235},
  year={1961},
  publisher={}
  
}

@article{carlet2016complementary,
  title={Complementary dual codes for counter-measures to side-channel attacks.},
  author={Carlet, Claude and Guilley, Sylvain},
  journal={Adv. Math. Commun.},
  volume={10},
  number={1},
  pages={131--150},
  year={2016}
}

@article{bhowmick2020non,
  title={Do non-free LCD codes over finite commutative Frobenius rings exist},
  author={Bhowmick, Sanjit and Fotue-Tabue, Alexandre and Mart{\'\i}nez-Moro, Edgar and Bandi, Ramakrishna and Bagchi, Satya},
  journal={Designs, Codes and Cryptography},
  volume={88},
  number={5},
  pages={825--840},
  year={2020},
  publisher={Springer}
}

\end{document}